\documentclass[11pt,reqno]{amsart}
\usepackage[T1]{fontenc}
\usepackage{lmodern}
\usepackage[letterpaper,margin=1.12in]{geometry}
\usepackage{amsmath,amssymb,amsthm,mathtools}
\usepackage{microtype}
\usepackage[hidelinks]{hyperref}

\newtheorem{theorem}{Theorem}[section]
\newtheorem{proposition}[theorem]{Proposition}
\newtheorem{lemma}[theorem]{Lemma}
\newtheorem{corollary}[theorem]{Corollary}
\theoremstyle{definition}
\newtheorem{definition}[theorem]{Definition}
\theoremstyle{remark}

\DeclareMathOperator{\Pic}{Pic}
\DeclareMathOperator{\NS}{NS}

\DeclareMathOperator{\Crit}{Crit}

\DeclareMathOperator{\Sym}{Sym}
\DeclareMathOperator{\Spec}{Spec}
\newcommand{\Z}{\mathbb Z}
\newcommand{\Q}{\mathbb Q}
\newcommand{\C}{\mathbb C}
\newcommand{\PP}{\mathbb P}
\newcommand{\F}{\mathbb F}

\newcommand{\et}{\mathrm{\acute et}}

\title[Potential Hilbert property for generalized Kummer varieties]
{Potential Hilbert property for generalized Kummer varieties}

\author{Ze Xu}

\date{December 23, 2026}


\begin{document}
\raggedbottom
\begin{abstract}
Let $A$ be an abelian surface over a finitely generated field $k$ of
characteristic zero. We prove that there exists a single finite extension
$K/k$ over which every generalized Kummer variety $K_n(A)$, $n\geq1$,
has the Hilbert property. This extends the theorem for Kummer
K3 surfaces due to Gvirtz-Chen and Mezzedimi.
\end{abstract}
\maketitle

\section{Introduction}\label{sec:intro}
\bigskip
Let $k$ be a finitely generated field of characteristic zero.
A normal geometrically integral variety $X/k$ has the
\emph{Hilbert property} (HP) if
$X(k)\setminus\bigcup_i f_i(Y_i(k))$ is Zariski dense for
every finite family of finite surjective morphisms
$f_i:Y_i\to X$ of degree greater than one with normal
integral sources \cite[Definition~1.1]{CDJLZ}.
For smooth proper varieties, the \emph{weak Hilbert property}
(WHP) requires this only for ramified (non-\'etale) covers
\cite[Definition~1.2]{CDJLZ}. Both imply density of rational
points; the potential properties (PHP and potential WHP)
mean that they hold after a finite extension of $k$.

Corvaja and Zannier \cite[Question-Conjectures~1 and~2]{CZ}
conjectured that density of rational points implies WHP
(and HP in the geometrically simply connected case) for
smooth projective varieties over number fields. Building on
Campana's conjecture \cite[Conjecture~III$_A$]{Campana},
Corvaja, Demeio, Javanpeykar, Lombardo and Zannier
\cite[Conjecture~1.7]{CDJLZ} predict the equivalence of
geometric specialness, potential density and potential WHP
for smooth proper geometrically connected varieties over a finitely generated field of characteristic zero.

For smooth proper varieties, HP implies geometric algebraic
simple connectedness \cite[Theorem~1.4]{CZ}, by Chevalley--Weil,
thin-set descent and stability under finite extensions
\cite[Theorem~3.8]{CDJLZ}, \cite[Proposition~3.2.1]{Serre},
\cite[Theorem~1.1]{BSFP}. Conversely, for geometrically simply
connected varieties HP and WHP coincide, as nontrivial connected
finite \'etale covers have no rational points. In particular,
these conjectures predict PHP for projective irreducible
hyper-K\"ahler varieties, which are simply connected and special
\cite[Theorem~5.1]{Campana}.

In this paper, we confirm this prediction for all generalized Kummer varieties.
Recall that for an abelian surface $A/k$ and $n\geq1$, the generalized
Kummer variety $K_n(A):=\mu^{-1}(0)$ is the zero fiber of the
summation morphism $\mu:A^{[n+1]}\to A$ and is hyper-K\"ahler
of dimension $2n$ \cite[Th\'eor\`eme~4]{Beauville}.

\begin{theorem}[Main Theorem]\label{thm:main}
Let $A$ be an abelian surface over a finitely generated field $k$ of
characteristic zero. Then there exists a finite extension $K/k$ such that
$K_n(A)_K$ has the Hilbert property for every $n\geq1$.
\end{theorem}

The case $n=1$ is due to Gvirtz-Chen and Mezzedimi
\cite[Corollary~A]{GCMEnriques}, who proved PHP for geometrically
Kummer K3 surfaces over such fields. Earlier cases include the
quartic $x^4+y^4=z^4+w^4$ over $\Q$ \cite[Theorem~1.6]{CZ} and
Kummer surfaces of products of positive-rank elliptic curves over
number fields \cite[Proposition~4.4]{Demeio}. PHP is also known
for K3 surfaces over number fields with two distinct elliptic
fibrations \cite[Theorem~1.1]{GCM} or a geometric automorphism of
positive entropy \cite[Theorem~1.2]{GHJX}. In higher dimensions,
Gong \cite[Theorem~1.3]{Gong} proved potential density over number
fields for hyper-K\"ahler varieties of the four known deformation
types ($K3^{[n]}$, generalized Kummer type for $n\geq2$, and
O'Grady's two types) admitting a rational Lagrangian fibration after
a finite extension. Our proof strategy requires no such fibration.

The starting point is the Hilbert--Chow birational equivalence
\[
 K_n(A)\sim_{\mathrm{bir}} A_0^{n+1}/S_{n+1},
 \qquad A_0^m=\ker(A^m\xrightarrow{\mu}A).
\]
Since $A_0^{n+1}\cong A^n$, potential density follows from that of
abelian varieties \cite[Theorem~A, p.~112]{FJ},
\cite[Corollary~1.8 and its proof]{CDJLZ}. To prove HP, however,
one must go beyond the thin image of the quotient map. As in the
work of Gvirtz-Chen and Huang on Jacobian Kummer varieties
\cite[Theorems~1.3--1.5, Proposition~5.1]{GCH}, we use twists
of the abelian cover and the avoidance theorem for ramified covers
of abelian varieties \cite[Theorem~1.3]{CDJLZ}. 
The main difficulty is to choose a suitable twist over a fixed field for each family of covers.

Our first idea is to reduce this choice to a fundamental-group
criterion (Section~\ref{sec:incidence}). Let a finite group $H$
act on an abelian variety $T$, freely away from a locus of
codimension at least two, and put $U=T^\circ/H$. The diagonal
section identifies the family of affine twists over $U$ with an
abelian scheme. Writing $h(t)=L_h(t)+a_h$, with $L_h$ a group
automorphism, the equivariant map
$ t\longmapsto\sum_{h\in H}L_h^{-1}h(t)$ is a translate of multiplication by $|H|$. 
It gives a section with full geometric $\ell$-adic Kummer translation monodromy for an odd prime $\ell\nmid |H|$. 
Thus avoiding finitely many finite \'etale covers of $U$ ensures density of rational points
on the corresponding twist.

We find such points using a smooth projective variety $S$ with
WHP and a morphism $j:S^\circ\to U$ from an open subset,
surjective on geometric fundamental groups. If the images of
boundary meridians normally generate the target group, every
geometrically connected finite \'etale cover of $U$ of degree
greater than one pulls back to a cover ramified over $S$ after
normalization. The WHP of $S$ therefore permits us to avoid both
the Kummer tests and the prescribed covers \'etale over $U$;
the remaining covers are handled on the abelian twist. In
particular, $j$ need not be dominant
(Theorem~\ref{thm:incidence}).

Our second idea is to realize these monodromy conditions by
addition fibers of curves (Section~\ref{sec:geometry}).
Let $A$ have dimension $d\geq2$ and let $i:C\to A_{\bar k}$
induce a Jacobian quotient with connected kernel $J_0$.
For $m\geq d+1$, suitable fibers $S_a$ of $\Sym^m C\to A$
map to $A_0^m/S_m$ by translation. A connectedness lemma for the ordered fibers gives surjectivity
on fundamental groups. Since the coinvariants
of the integral zero-sum lattice under $S_m$ vanish for $m\geq3$,
a transposition meridian normally generates the target group.
This uses the integral surjectivity of $H_1(C,\Z)\to H_1(A,\Z)$,
not just surjectivity over $\Q$.

For $m\geq\max\{d+1,g(C)\}$, the Abel--Jacobi map allows us
to choose $S_a$ birational to $J_0\times\PP^{m-g(C)}$. Potential
density on $J(C)$ and $J_0$ gives the required choices of
fiber and translation over one finite extension, independently
of $m$, with $S_a$ having WHP. This yields HP for the quotients
$A_0^m/S_m$ of any abelian variety of dimension at least two
for all sufficiently large $m$ (Theorem~\ref{thm:zerosum} and
Corollary~\ref{cor:generalexist}).

Finally, for an abelian surface, we glue polarizations to embed
its dual in an indecomposable principally polarized abelian
variety of dimension at most three, hence in a Jacobian.
Duality gives a Jacobian quotient onto $A$ with connected kernel
(Section~\ref{sec:genus}). Theorem~\ref{thm:zerosum} applies
for every $m\geq3$ over a single finite extension, which, together
with the Kummer K3 case, proves the Main Theorem.
\bigskip
\section{Finite quotients of abelian varieties}\label{sec:incidence}
\bigskip
To establish HP for a finite quotient of an abelian variety,
we seek a twist of the quotient map with dense rational points
and a rational point whose image avoids the prescribed covers
that are \'etale over the free quotient. The criterion below
reduces this choice to avoiding the images of finitely many
finite \'etale covers of the free quotient.

Throughout this section, $K$ is a finitely generated field of
characteristic zero. By a cover we mean a finite surjective
morphism of normal integral varieties; it is ramified if it is
not \'etale. A normal integral $K$-variety with a $K$-point is
geometrically integral: the algebraic closure of $K$ in its
function field lies in every nonempty affine coordinate ring
by normality, and evaluation at a $K$-point forces this
constant field to be $K$. In characteristic zero the function
field is then regular over $K$. Thus we may disregard
non-geometrically integral sources in rational-point images.
Normality is preserved under algebraic field extensions in
characteristic zero, and normalization in a finite extension
of the function field is finite, since varieties are Nagata
\cite[\S~28.13 and Lemma~29.18.2, Tag~035B]{Stacks}.

For normal varieties, HP is equivalent to non-thinness of
the set of rational points in the sense of
\cite[\S~3.1]{Serre}: on a dense open, a dominant generically
finite map can be replaced by the normalization in the
corresponding function field, omitting the image of the
remaining lower-dimensional locus. Thinness is invariant
under restriction to a dense open, giving birational
invariance of HP. We use preservation of HP under finite
extensions \cite[Proposition~3.2.1]{Serre},
\cite[Theorem~1.1]{BSFP}, and birational invariance of WHP for
smooth proper varieties \cite[Proposition~3.1]{CDJLZ}
(with the corrected proof in \cite{CDJLZcorr}). The main arithmetic inputs are the following.

\begin{theorem}[{\cite[Theorems~1.3 and~1.9]{CDJLZ}}]\label{thm:CD}
Let $B/K$ be an abelian variety and $\Omega\subset B(K)$ a Zariski-dense
subgroup. For any finite family of ramified covers of $B$, some coset
of a finite-index subgroup of $\Omega$ avoids their rational-point
images. Moreover, products of smooth proper geometrically integral
varieties with WHP have WHP.
\end{theorem}

The product theorem is due to Javanpeykar and Wittenberg, as noted
in \cite[Theorem~1.9]{CDJLZ}; see also the correction to
Lemma~2.17 of that paper in \cite{CDJLZcorr}.
In particular, $B\times\PP^r$ has WHP
if $B(K)$ is dense, since $K$ is Hilbertian. Every abelian
variety over $K$ acquires dense rational points over a finite
extension \cite[Corollary~1.8 and its proof]{CDJLZ}: by Poincar\'e
complete reducibility \cite[Proposition~12.1]{MilneAV}, it
is geometrically isogenous to a product of simple abelian
varieties. Define the factors and isogeny over a finite
extension, and use the rank theorem of Frey--Jarden
\cite[Theorem~A, p.~112]{FJ} to obtain a nontorsion point on
each factor over a further finite extension. On each simple factor, the identity component of the
Zariski closure of the cyclic subgroup has positive dimension
and hence is the whole factor. The product of these dense
subgroups is dense, as is its image under the isogeny.

For the geometric arguments, fix an embedding of the algebraic
closure of the ground field into $\C$. We write $\pi_1$ and
$\pi_1^{\et}$ for topological and \'etale fundamental groups.
For smooth varieties, invariance under algebraically closed base
extension and comparison identify the geometric \'etale
fundamental group with the profinite completion of the
topological group \cite[Theorem~1.1]{Landesman}, \cite[Expos\'e XII, \S~5]{SGA1}.
In characteristic zero, the tame and full \'etale fundamental groups coincide.
We also use purity across subsets of codimension at least two \cite[Expos\'e X, Corollaire~3.3]{SGA1}.
Base points will generally be omitted.

\subsection{Avoidance and specialization}

Theorem~\ref{thm:CD} also permits simultaneous avoidance of
finite \'etale covers with no rational points above a common
rational point.

\begin{lemma}\label{lem:etale}
Let $B/K$ be an abelian variety with $B(K)$ Zariski dense, and let
$E_i\to B$ be finitely many finite \'etale morphisms with no
$K$-point above $0$. Their rational-point images, together with
those of any finite family of ramified covers of $B$, can be
avoided by a Zariski-dense subset of $B(K)$.
\end{lemma}

\begin{proof}
Choose $m>0$ divisible by the orders of the geometric monodromy
groups of the $E_i$. On the integral lattice of the complex
torus $B(\C)$, $[m]$ acts by multiplication by $m$, hence
also on its profinite completion. Thus the geometric
monodromy of $[m]^*E_i$ is trivial. The fundamental-group
exact sequence, split by the origin
\cite[Lemma~58.14.3, Tag~0BTX]{Stacks}, implies that
$[m]^*E_i$ is pulled back from its fiber over $0$, which is
the fiber of $E_i$ over $0$.
Thus $[m]B(K)$, dense by surjectivity of $[m]$, avoids the
images of all the $E_i(K)$. If there are no ramified covers,
this suffices. Otherwise apply Theorem~\ref{thm:CD} to
$[m]B(K)$. The resulting coset is dense: finitely many
translates of the closure of a finite-index subgroup cover
the irreducible variety $B$.
\end{proof}

We next give a specialization criterion for density in the
fibers of an abelian scheme. The following observation detects
the full $\ell$-adic image at a finite level.

\begin{lemma}\label{lem:compact}
For an odd prime $\ell$, every closed subgroup $G$ of
$\operatorname{GL}_N(\Z_\ell)$ admits a continuous finite quotient
$Q$ such that any closed subgroup of $G$ surjecting onto $Q$
equals $G$.
\end{lemma}

\begin{proof}
For $r\geq1$, let $G_r=G\cap(1+\ell^rM_N(\Z_\ell))$ and view
$V_r=G_r/G_{r+1}$ as a subspace of $M_N(\F_\ell)$ via
$1+\ell^rX\mapsto X\bmod\ell$. The congruence
\[
 (1+\ell^rX)^\ell\equiv1+\ell^{r+1}X\pmod{\ell^{r+2}}
\]
gives $V_r\subseteq V_{r+1}$. Choose $r_0$ beyond which these
subspaces stabilize, and put $Q=G/G_{r_0+1}$. If a closed
subgroup $D\subseteq G$ surjects onto $Q$, then $D\cap G_{r_0}$
surjects onto $V_{r_0}$. Taking successive $\ell$-th powers
gives surjectivity of $D\cap G_r\to V_r$ for every $r\geq r_0$.
Successively correcting an element of $G_{r_0}$ modulo
$G_{r+1}$ by elements of $D\cap G_r$, for $r\geq r_0$,
approximates it arbitrarily closely by elements of $D$.
Closedness gives $G_{r_0}\subseteq D$, and hence $D=G$.
\end{proof}

Let $\mathcal B\to U$ be an abelian scheme of relative dimension
$b$ over a smooth geometrically integral $K$-variety, and let
$P$ be a section. Fix an odd prime $\ell$. A choice of compatible
division points of $P$ in a geometric fiber, in the torsors
$[\ell^r]^{-1}(P)$ under $\mathcal B[\ell^r]$, gives the
affine Kummer representation
\[
 \rho_P:\pi_1^{\et}(U)\longrightarrow
 T_\ell\rtimes\operatorname{GL}(T_\ell)
 \subset\operatorname{GL}_{2b+1}(\Z_\ell),
\]
where $T_\ell$ is the Tate module of that fiber and the
linear part is its monodromy representation. The affine
part records the differences between the chosen division
points and their translates under monodromy. Denote the
image by $G$; it is compact and hence closed. Changes of
base point, basis and compatible division points conjugate
the representation in the affine group and preserve the
index of $G\cap T_\ell$ in $T_\ell$.

\begin{lemma}\label{lem:kummer}
If $G\cap T_\ell$ has finite index in $T_\ell$, then
$\langle P_u\rangle$ is Zariski dense in $\mathcal B_u$ at all
$u\in U(K)$ outside the images of finitely many connected finite
\'etale covers of $U$ of degree greater than one.
\end{lemma}

\begin{proof}
Let $Q$ be as in Lemma~\ref{lem:compact} and let $D\to U$
be the connected $Q$-torsor associated to $\rho_P$ modulo $Q$.
For a rational point $u$, pullback along $\Spec K\to U$
gives the affine representation on division points of $P_u$,
after transport along an \'etale path.
For each conjugacy class of maximal proper subgroups $M$ of $Q$,
consider the connected finite \'etale cover $D/M\to U$ of
degree $[Q:M]>1$. The fiber above $u\in U(K)$ has a $K$-point
if and only if the specialized Galois image in $Q$ fixes
a coset in $Q/M$. Every proper subgroup lies in a maximal
proper subgroup. Outside the rational-point images
of these covers, the specialized affine image (up to conjugacy
in $G$) therefore surjects onto $Q$. Being compact, it is closed
and hence equals $G$ by Lemma~\ref{lem:compact}. The covers need not be
geometrically connected.

Suppose that $\langle P_u\rangle$ is not dense. The identity
component of its geometric Zariski closure is a Galois-stable
abelian subvariety and hence descends to $K$. The quotient by
this subvariety is a positive-dimensional abelian variety $B_1/K$
on which the image $Q_1$ of $P_u$ is torsion, since the component
group of the closure is finite.
Write $q_1:\mathcal B_u\to B_1$ for the quotient. For
$z\in B_1[\ell^r](\bar K)$, lift $z$ to a point $y$ of
$\mathcal B_u(\bar K)$. Since $[\ell^r]y$ is in the
abelian kernel of $q_1$, it is divisible there by $\ell^r$.
Subtracting such a division point from $y$ gives an
$\ell^r$-torsion lift of $z$. The inverse limit of the
finite nonempty sets of lifts of the levels of a compatible
system is nonempty. Consequently $T_\ell(q_1)$ is surjective.

Let $N$ be the kernel of the specialized linear Galois
representation. It fixes all $\ell$-power torsion of $B_1$ by surjectivity
of $T_\ell(q_1)$, and fixes a compatible system of division
points of $Q_1$. Indeed, write $Q_1$ as the sum of its
$\ell$-primary and prime-to-$\ell$ parts. The first has
compatible division points in $B_1[\ell^\infty](\bar K)$;
the second can be divided uniquely within its finite
$K$-rational cyclic subgroup. Any
other system differs by an element of $T_\ell(B_1)$, also
fixed by $N$. Since the specialized affine image is $G$
(after identifying the Tate modules by an \'etale path),
the image of $N$ is precisely $G\cap T_\ell$. Functoriality
of division points therefore gives
\[
 G\cap T_\ell\longrightarrow T_\ell(B_1),\qquad v\longmapsto0.
\]
This contradicts finite index of $G\cap T_\ell$ in $T_\ell$,
since the image of a finite-index subgroup under a
surjection has finite index and $T_\ell(B_1)$ has positive rank.
\end{proof}

\subsection{A criterion for HP}

We now combine these lemmas in a geometric criterion for
choosing a suitable twist.

Let $T/K$ be an abelian variety with an action of a finite constant
group $H$ by $K$-automorphisms of the underlying variety. Suppose
the free locus $T^\circ$ is nonempty and its complement has
codimension at least two. Write $Z=T/H$ and $U=T^\circ/H$.
The finite quotient exists by
\cite[Expos\'e V, Corollaire~1.5 and Proposition~1.8]{SGA1}.
On invariant affine opens the coordinate rings of $Z$ are
invariant subrings of normal domains. Invariants commute
with extension of the ground field by the averaging
projector, so the same holds over $\bar K$; thus $Z$ is
normal and geometrically integral. The free quotient $T^\circ\to U$
is a finite \'etale $H$-torsor
\cite[Lemma~66.14.2, Tag~07S7]{Stacks}; hence $U$ is smooth.

\begin{theorem}\label{thm:incidence}
Suppose $\Sigma\subset U(K)$ is nonempty and is not contained in
the union of the rational-point images of any finite family of
connected finite \'etale covers of $U$ of degree greater than one.
Then $Z$ has HP.

In particular, this holds if there exist a smooth projective
geometrically integral variety $S/K$, a nonempty open
$S^\circ\subset S$, and a morphism $j:S^\circ\to U$ such that
\begin{enumerate}
\item $j_*:\pi_1^{\et}(S^\circ_{\bar K})\to
\pi_1^{\et}(U_{\bar K})$ is surjective;
\item either $S$ has HP, or $S$ has WHP and the images of the
meridians of the divisorial boundary of $S^\circ$ normally
generate $\pi_1^{\et}(U_{\bar K})$ as a closed normal subgroup.
\end{enumerate}
\end{theorem}

A boundary meridian is a small complex loop transverse to a
boundary divisor at a smooth point away from the other boundary
components, transported to the base point. In \'etale statements,
we use its image in the geometric \'etale fundamental group.
Its conjugacy class is independent of the transport path.
It acts trivially on covers extending \'etale over $S$.
The criterion does not require $j$ to be dominant.

\begin{proof}
By rigidity \cite[Corollary~2.2]{MilneAV}, write
$h(t)=L_h(t)+a_h$, where $a_h=h(0)$ and $L_h$ is a group
automorphism, so $L_{hg}=L_hL_g$. Write $T_{\rm lin}$ for
$T$ with this linear action. Descent along the torsor
$T^\circ\to U$ gives an abelian scheme and a family of affine
twists,
\[
 \mathcal B=(T^\circ\times T_{\rm lin})/H,\qquad
 \mathcal T=(T^\circ\times T)/H.
\]
In both quotients $H$ acts on the first factor as given,
and on the second factor linearly for $\mathcal B$ and
affinely for $\mathcal T$. Both actions on the products
are free, and the quotients exist by the same quotient
theorem. Over $T^\circ$ they recover the respective trivial
families with their descent data; the group law, inverse
and identity of the constant abelian scheme descend for
$\mathcal B$. The equivariant isomorphism
$(t,z)\mapsto(t,z-t)$, with inverse $(t,w)\mapsto(t,w+t)$,
identifies $\mathcal T$ with $\mathcal B$, taking the diagonal
section to the zero section.

Consider the morphism
\[
 F:T^\circ\longrightarrow T,\qquad
 F(t)=\sum_{h\in H}L_h^{-1}h(t)=[|H|]t+b_0,
 \qquad b_0=\sum_{h\in H}L_h^{-1}a_h.
\]
Reindexing the sum using $L_{hg}=L_hL_g$ gives
$F(g(t))=L_gF(t)$, so $F$ defines a section $P$ of $\mathcal B$.
Choose an odd prime $\ell\nmid |H|$. Over $T^\circ_{\bar K}$ the
linear monodromy is trivial, and the division torsors of $P$
are the pullbacks along $F$ of the connected
$T[\ell^r]$-torsors $[\ell^r]:T_{\bar K}\to T_{\bar K}$.
Purity identifies $\pi_1^{\et}(T^\circ_{\bar K})$ with
$\pi_1^{\et}(T_{\bar K})$. On the $\ell$-adic quotient of
this group, $F$ induces multiplication by $|H|$, a unit
in $\Z_\ell$, since a translation of a complex torus
induces the identity on its fundamental group. The
geometric translation image therefore surjects onto every
$T[\ell^r](\bar K)$ and, being compact, equals $T_\ell$. Lemma~\ref{lem:kummer} therefore supplies
finitely many connected finite \'etale covers of $U$ such that
$\mathcal B_u(K)$ is dense whenever $u\in U(K)$ avoids their
rational-point images.

Now fix any finite family $f_i:W_i\to Z$ of covers of degree
greater than one, discarding non-geometrically integral sources.
The restrictions of those $f_i$ that are \'etale over $U$ are
connected finite \'etale covers of the same degree. Add them
to the Kummer tests and choose $u\in\Sigma$ outside all their
rational-point images. Only $u$ and the twist, not $K$, depend
on this family. Put $T^\xi=\mathcal T_u$, an abelian variety
with origin $x$ given by the diagonal section. It has dense
rational points. The second projection induces a finite
surjective morphism $p:T^\xi\to Z$ with $p(x)=u$.
Indeed, if $t_0\in T^\circ(\bar K)$ lies above $u$, the
isomorphism $T_{\bar K}\to T^\xi_{\bar K}$ given by
$z\mapsto[t_0,z]$ identifies $p_{\bar K}$ with the original
quotient map and takes $t_0$ to $x$. Finiteness and
surjectivity descend from this base change. In particular,
$V=p^{-1}(U)$ has complement of codimension at least two
and $V\to U$ is finite \'etale, geometrically connected and
geometrically Galois; it need not be Galois over $K$.

For each $i$ form
\[
 P_i=f_i^{-1}(U)\times_U V.
\]
It is normal, being finite \'etale over $f_i^{-1}(U)$.
Each connected component is integral by normality and
surjects onto $f_i^{-1}(U)$, since finite \'etale maps have
open and closed image. It is finite over $V$, by base
change of $f_i$, and has dimension $\dim V$; its closed image
is therefore all of the integral variety $V$. Normalize $T^\xi$ in the function
fields of these components. The resulting finite covers restrict
over $V$ to the components of $P_i$.
If $f_i$ is \'etale over $U$, they are \'etale by purity and
have no rational point over $x$, since $(P_i)_x=(W_i)_u$.

If $f_i$ is not \'etale over $U$, the geometric deck group
of $V\to U$ acts transitively on the components of
$(P_i)_{\bar K}$. Indeed, each component is normal integral
and dominates $(f_i^{-1}(U))_{\bar K}$, by the preceding
argument after base change; its generic point corresponds
to a field factor of the generic torsor algebra, whose
invariant algebra is the function field of
$(f_i^{-1}(U))_{\bar K}$. If the field factors formed more than one
orbit, the sum of the primitive idempotents in one orbit would
be a nontrivial invariant idempotent, a contradiction.
The deck transformations preserve \'etaleness of the component
maps to $V_{\bar K}$. If one were \'etale, all would be so,
and descent along the surjective \'etale morphism
$V_{\bar K}\to U_{\bar K}$ and the faithfully flat base
extension $U_{\bar K}\to U$ would make $f_i$ \'etale over $U$, a
contradiction. Each geometrically integral normalization
restricts over $V_{\bar K}$ to exactly one of these components
and is therefore ramified. Its degree is greater than one,
as a finite birational morphism onto a normal variety is an
isomorphism. The other normalizations have no rational points.
No assumption about intermediate \'etale subcovers is needed.

Apply Lemma~\ref{lem:etale}, with origin $x$, to the finite
\'etale normalizations and the geometrically integral
ramified normalizations. Intersect the resulting dense set with $V$.
Its image in $Z(K)$ avoids every $f_i(W_i(K))$: otherwise
there would be a rational point of $P_i$ above a chosen
point of $V$, contrary to avoidance of the normalized covers. Dominance of $p$ proves the first
assertion.

For the second assertion, take $\Sigma=j(S^\circ(K))$,
which is nonempty since HP or WHP implies density of $S(K)$.
A connected finite \'etale cover of the smooth $U$ has a
normal integral source; discard those that are not
geometrically connected, since they have no rational points. Condition (1) implies that
each remaining test pulls back to a geometrically connected
\'etale cover of $S^\circ$ of the same degree. Normalizing $S$
in its function field gives a finite geometrically integral cover
of that degree. In the WHP
alternative of (2), it must be ramified: otherwise the images
of all boundary meridians lie in the kernel of the original
geometric monodromy action. This kernel is closed and normal,
so (2) forces the action to be trivial, contrary to its
transitivity in degree greater than one. In either case, HP or
WHP of $S$ gives a point of $S^\circ(K)$ outside the images of
any finite family of these normalizations. Over $S^\circ$
they are precisely the pullback covers; a rational lift of
$j(s)$ to a test cover would therefore give a rational lift
of $s$. Hence the image of the chosen point in $U(K)$
establishes the required property of $\Sigma$.
\end{proof}
\bigskip
\section{Symmetric zero-sum quotients}\label{sec:geometry}
\bigskip
In this section, we apply Theorem~\ref{thm:incidence} to the permutation action
of $S_m$ on $A_0^m$, using fibers of the addition map on a
symmetric power of a curve. The essential condition on the
curve is surjectivity on integral homology, rather than generation
of $A$ up to isogeny.

\begin{definition}\label{def:primitive}
A morphism $i:C\to A$ from a smooth projective geometrically connected
curve to an abelian variety is \emph{integrally primitive}
if the induced homomorphism of abelian varieties $\varphi:J(C)\to A$ is surjective with connected kernel.
\end{definition}

Over $\C$, the Abel--Jacobi map identifies $H_1(C,\Z)$
with $H_1(J(C),\Z)$. For a surjective homomorphism of complex
tori, the components of the kernel are indexed by the
cokernel of the map of integral lattices. Conversely,
surjectivity on integral lattices implies surjectivity on
the ambient real vector spaces and hence on the tori.
Thus integral primitivity is equivalent to surjectivity of
$H_1(C,\Z)\to H_1(A,\Z)$. We do not require $i$ to be
generically injective.

\begin{theorem}\label{thm:zerosum}
Let $A/k$ be an abelian variety of dimension $d\geq2$ over a finitely
generated field of characteristic zero. Suppose $A_{\bar k}$ admits
an integrally primitive morphism from a smooth projective connected
curve of genus $g$. There is a finite extension $K/k$ such that
$A_0^m/S_m$ has HP over $K$ for every $m\geq\max\{d+1,g\}$,
where $A_0^m=\ker(A^m\xrightarrow{\mu} A)$.
\end{theorem}

\subsection{Two fundamental-group lemmas}

The first lemma controls the fundamental group of a smooth
fiber; the second lifts normal generation through a group
extension.

\begin{lemma}\label{lem:connectedfibers}
Let $X$ be a smooth connected projective complex variety and
$(r,s):X\to B\times A$ a morphism to a product of abelian varieties
surjective on fundamental groups. Suppose $s$ is surjective and
$\operatorname{codim}_X\Crit(s)\geq2$. Then every fiber of $s$ is
connected, and every smooth fiber $X_a$ induces a surjection
$\pi_1(X_a)\to\pi_1(B)$ via $r$.
\end{lemma}

\begin{proof}
For any connected finite \'etale cover $B'\to B$, including
the trivial one, put $X'=X\times_B B'$ and let $s':X'\to A$
be the induced morphism. Fix compatible base points.
Write $\Lambda'=\pi_1(B')\subset\pi_1(B)$.
As $(r,s)_*$ is surjective, the pullback of $B'$ is connected
and its fundamental group corresponds to the preimage of
$\Lambda'\times\pi_1(A)$ under $(r,s)_*$. Its image is
therefore all of $\pi_1(B')\times\pi_1(A)$; in particular,
$s'_*$ is surjective.
Since $X'\to X$ is surjective and \'etale, $s'$ is surjective
and $\Crit(s')$ is the inverse image of $\Crit(s)$. Thus $X'$
is smooth, projective and integral, with
$\operatorname{codim}_{X'}\Crit(s')\geq2$.

Consider the Stein factorization
$X'\xrightarrow{h} A'\xrightarrow{v} A$
\cite[Theorem~37.53.4, Tag~03H0]{Stacks}.
Here $A'$ is normal integral, $h$ is surjective with
connected fibers, and $v$ is finite dominant, hence
generically \'etale in characteristic zero. If $v$ were
not \'etale, purity for its normal source and regular target
\cite[Lemma~58.21.4, Tag~0BMB]{Stacks} would give a
codimension-one point of $A'$ at which $v$ is not \'etale.
Shrinking around that point, $A'$ is smooth and the closure
of the point is a Cartier divisor along which $dv$ is not
surjective (the finite map has source and target of equal
dimension). Its pullback along $h$ is a nonempty effective
Cartier divisor, since $h$ is surjective and $X'$ is integral.
By the chain rule it lies in $\Crit(s')$, a contradiction. Hence $v$ is
\'etale, and surjectivity of $s'_*$ forces it to have
degree one. All fibers of $s'$ are therefore connected.

Taking $B'=B$ proves connectedness of the fibers of $s$.
For arbitrary $B'$, the fiber of $s'$ over $a$ identifies
with $X_a\times_B B'$ and is connected. Thus every connected
finite \'etale cover of $B$ pulls back to a connected cover
of $X_a$. If the image of
$\pi_1(X_a)$ in the finitely generated abelian group $\pi_1(B)$
were proper, its cokernel would admit a nontrivial finite
quotient. The corresponding connected finite cover of $B$
would pull back to a disconnected cover of $X_a$, a contradiction.
Thus $\pi_1(X_a)\to\pi_1(B)$ surjects onto the integral lattice.
\end{proof}

\begin{lemma}\label{lem:coinvariants}
Let $1\to L\to G\to H\to1$ be an extension with $L$ abelian and
$L_H=0$ for the conjugation action (which factors through $H$
because $L$ is abelian). Every subset of $G$ whose image
normally generates $H$ normally generates $G$.
\end{lemma}

\begin{proof}
If $N$ is the normal closure of the subset, then $G=LN$.
Consequently, $G/N$ is an abelian quotient of $L$ on which
conjugation by $G$ is trivial. It is thus a quotient of $L_H=0$.
\end{proof}

\subsection{Monodromy of the addition fibers}

We now verify the two fundamental-group conditions of the
quotient criterion.

Fix an integrally primitive morphism $i:C\to A$ over $\bar k$,
and integers $d=\dim A\geq2$ and $m\geq d+1$. Put $T=A_0^m$,
let $T^\circ$ be its distinct-coordinate locus, and set
$U=T^\circ/S_m$. Write
\[
 s:C^m\to A,\qquad (p_\nu)\mapsto\sum_\nu i(p_\nu),
 \qquad R_a=s^{-1}(a),\quad S_a=R_a/S_m.
\]
In characteristic zero, for any finite group $H$ acting
over a base, averaging by $|H|^{-1}\sum_{h\in H}h$ is a
projector onto the invariant functions. Its direct-sum
decomposition persists under arbitrary base change on
the base, including nonflat base change to a fiber. Thus
$S_a$ is the scheme-theoretic fiber of $\Sym^m C\to A$.

For $c$ with $mc=-a$, we have an equivariant morphism
\[
 \iota_a:R_a\longrightarrow T,\qquad
 (p_\nu)\longmapsto(i(p_\nu)+c)_\nu.
\]
Set $R_a^\circ=\iota_a^{-1}(T^\circ)$ and
$S_a^\circ=R_a^\circ/S_m$, with induced morphism
$j_a:S_a^\circ\to U$. Changing $c$ only translates $T$ by a diagonal $m$-torsion
point. This translation commutes with $S_m$ and preserves
$T^\circ$, so the fundamental-group conditions on $j_a$
are independent of this choice.

\begin{proposition}\label{prop:surj}
There is a nonempty Zariski-open subset of $A$ such that, for
every complex point $a$ in it,
$R_a$ and $S_a$ are smooth projective connected varieties,
$S_a^\circ$ is nonempty, and $j_a$ induces a surjection
$\pi_1(S_a^\circ(\C))\to\pi_1(U(\C))$.
A meridian of a boundary divisor of $S_a^\circ\subset S_a$
maps to a normal generator of $\pi_1(U)$.
\end{proposition}

\begin{proof}
We work over $\C$, using an embedding $\bar k\hookrightarrow\C$.
First consider any weighted addition map
\[
 s_{\mathbf w}:C^q\to A,\qquad
 (p_\nu)\longmapsto\sum_{\nu=1}^q w_\nu i(p_\nu),
\]
where $q\geq d$ and all $w_\nu$ are nonzero integers.
A tuple is critical precisely when there is a nonzero invariant one-form $\omega$ on $A$
such that $i^*\omega$ vanishes at every $p_\nu$. The pullback
on one-forms is injective, being the composite of $\varphi^*$
with the Abel--Jacobi isomorphism on one-forms
\cite[Proposition~5.3(b)]{MilneJV}. Since the weights
are nonzero, they do not affect the critical-point condition.
The incidence of these tuples
with the projective classes of such forms is closed in
$C^q\times\PP(H^0(A,\Omega_A^1))$: the conditions are the
vanishing of the evaluations of the universal form.
Projection to the projective space has finite fibers,
since the nonzero differential $i^*\omega$ on $C$ has
finitely many zeros. It follows that
\[
 \dim\Crit(s_{\mathbf w})\leq d-1.
\]
Since $q\geq d$, there is a point at which $ds_{\mathbf w}$
is surjective. Every such map is therefore dominant and,
by properness, surjective. In particular $\Crit(s)$ has
codimension at least two.

Split the summation map $A^m\to A$ by the last factor:
$x\mapsto (x-(0,\ldots,0,\sum x_\nu),\sum x_\nu)$
identifies $A^m$ with $T\times A$. Thus $i^m:C^m\to A^m$
becomes a morphism $(r,s):C^m\to T\times A$. It is surjective on fundamental groups by integral
primitivity. Lemma~\ref{lem:connectedfibers} gives connectedness
of the fibers of $s$ and surjectivity of $\pi_1(R_a)\to\pi_1(T)$
for smooth fibers. On $R_a$, the difference $\iota_a-r$
is the constant point $(c,\ldots,c,c+a)$ of $T$, so the
maps on fundamental groups agree up to translation.
The quotient fibers $S_a$ are connected. Since symmetric powers
of a smooth curve are smooth \cite[Proposition~3.2]{MilneJV}, generic
smoothness and properness of the two dominant addition maps
ensure that $R_a$ and $S_a$ are smooth and integral over a
nonempty open of $A$. The tuples with pairwise distinct images in $A$ form a
nonempty open of $C^m$, since $i$ is nonconstant; their
image is dense by dominance and constructible by
Chevalley's theorem \cite[Theorem~29.23.3, Tag~054K]{Stacks}.
A dense constructible subset of an
integral variety contains a nonempty open. Further
shrinking thus ensures $R_a^\circ\ne\varnothing$.

Each coincidence diagonal in $T$ is the kernel of the
surjective homomorphism $T\to A$ given by the difference
of two coordinates (using a third coordinate to compensate
the sum). It has codimension $d$, as all fibers of a
surjective homomorphism of abelian varieties have dimension
$\dim T-d$. General
position gives a surjection $\pi_1(R_a^\circ)\to\pi_1(R_a)$
and an isomorphism $\pi_1(T^\circ)\simeq\pi_1(T)$:
by transversality to a smooth stratification of the removed
algebraic subset, loops avoid a subset of positive complex
codimension and homotopies avoid one of complex codimension
at least two. Hence $\pi_1(R_a^\circ)\to\pi_1(T^\circ)$ is surjective.
The equivariant map identifies $R_a^\circ\to S_a^\circ$
with the pullback of $T^\circ\to U$, because an equivariant
map between torsors over the same base is an isomorphism.
Both total spaces are connected, being nonempty opens of
integral varieties. Choosing a base point of $R_a^\circ$
and its images, the exact sequences of the connected
topological $S_m$-torsors give the diagram
\[
\begin{array}{ccccccccc}
1&\to&\pi_1(R_a^\circ)&\to&\pi_1(S_a^\circ)&\to&S_m&\to&1\\
 &&\downarrow&&\downarrow&&\Vert\\
1&\to&\pi_1(T^\circ)&\to&\pi_1(U)&\to&S_m&\to&1
\end{array}
\]
now gives surjectivity of $(j_a)_*$.

For normal generation, put $\Lambda=H_1(A(\C),\Z)$ and
$\Lambda_0=\ker(\Lambda^m\xrightarrow{\sum}\Lambda)$.
The kernel of the bottom extension is $\pi_1(T)=\Lambda_0$.
By equivariance of $T^\circ\hookrightarrow T$, conjugation
on this abelian kernel is the permutation action of $S_m$.
Its coinvariants vanish: for distinct indices $i,j,r$,
\[
 (1-(ij))\bigl(\lambda(e_i-e_r)\bigr)=\lambda(e_i-e_j),
\]
and the right-hand sides generate $\Lambda_0$ as $\lambda$
and the indices vary. Since the conjugates of any one transposition generate
$S_m$, Lemma~\ref{lem:coinvariants} shows that every lift
of a transposition normally generates $\pi_1(U)$.

It remains to realize such a lift by a meridian. On
$\Delta=\{p_1=p_2\}\subset C^m$, the restriction of $s$ is
the weighted addition map with weights $(2,1,\ldots,1)$.
It is dominant by the preceding estimate, since $m-1\geq d$.
Moreover, $i$ is generically immersive, being nonconstant in
characteristic zero. The locus where $s|_\Delta$ is submersive,
$i$ is immersive at the entries and there are no other
coincidences of images is thus a nonempty open of $\Delta$.
By dominance and constructibility, its image contains a nonempty
open of $A$. For $a$ in this open, choose such a point of
$R_a\cap\Delta$. In the smooth fiber $R_a$ the
diagonal cuts out a smooth divisor near the chosen point.

The stabilizer is $\langle(12)\rangle$. Using a common local
coordinate $z$ for the first two entries, put
$u=(z_1+z_2)/2$ and $v=(z_1-z_2)/2$. Since $s|_\Delta$ is
submersive, the implicit function theorem solves the fiber
equations for $d$ of the coordinates fixed by the involution.
Invariance and uniqueness give fiber coordinates in which
the involution sends $v$ to $-v$ and fixes the others.
The local coincidence locus is exactly $v=0$: an immersive
analytic branch of a curve is locally embedded, and the
remaining images lie in pairwise disjoint neighborhoods
away from that branch.
Locally the quotient by $S_m$ is the quotient by the
stabilizer of the chosen tuple, given in the transverse direction
by $v\mapsto v^2$. Thus a meridian around the boundary divisor
has permutation monodromy $(12)$ up to conjugacy: the transverse
loop exchanges the two sheets. The torsor pullback diagram shows
that its image under $j_a$ has the same permutation monodromy.
This proves normal generation.

The smoothness loci, the distinct-image locus and the
submersive locus on $\Delta$ used above are all defined
algebraically over $\bar k$. Their constructible images
contain the indicated nonempty opens over $\bar k$.
Intersecting these opens gives the required parameter
open, independently of the choice of $c$. By comparison, we obtain
surjectivity on geometric \'etale fundamental groups. The image
of the meridian normally generates the target as a closed
normal subgroup, by density of the topological fundamental group
in its profinite completion.
\end{proof}

\subsection{The Abel--Jacobi map and the ground field}

It remains to choose fibers satisfying Proposition~\ref{prop:surj}
and having WHP over a finite extension independent of $m$.
The Abel--Jacobi map makes such a choice possible.

\begin{proof}[Proof of Theorem~\ref{thm:zerosum}]
By finite presentation, choose a finite extension $k'/k$
over which $C,i$ and a point $p_0\in C(k')$ are defined.
Put $J=J(C)$ and let $\varphi:J\to A$ be induced by
$i-i(p_0)$ via the universal property of the Abel--Jacobi
map \cite[Proposition~6.1]{MilneJV}. By integral primitivity
$\varphi$ is surjective with geometrically connected kernel
$J_0$, an abelian variety, possibly zero. By potential density for $J\times J_0$, choose
a finite extension $K/k'$ such that $J(K)$ and $J_0(K)$ are
dense. Fix $K$ independently of $m$.

For $m\geq\max\{d+1,g\}$ the addition map factors as
\[
 \Sym^m C\xrightarrow{\alpha_m}\Pic^m(C)
 \xrightarrow{\beta_m}A,\qquad
 \beta_m(L)=\varphi(L(-mp_0))+mi(p_0).
\]
This follows from the identity on effective divisors
$D=\sum_\nu p_\nu$, and hence on the whole symmetric power.
Translation by $\mathcal O_C(mp_0)$ identifies $\Pic^m(C)$
with $J$ and $\beta_m$ with a translate of $\varphi$.
Since $\varphi$ is surjective with geometrically connected
abelian kernel, the fibers of $\beta_m$ are geometrically
integral $J_0$-torsors. The nonspecial locus $V_m\subset\Pic^m(C)$,
defined by $h^1(C,L)=0$, is open by upper semicontinuity
\cite[Lemma~36.32.1, Tag~0BDN]{Stacks} and is dense. Indeed, by Serre
duality its complement is the image of $\Sym^{2g-2-m}C$ under
$D\mapsto\omega_C(-D)$, of dimension at most $2g-2-m<g$,
or is empty if $m>2g-2$.

Let $O_m\subset A_{\bar K}$ be the open of
Proposition~\ref{prop:surj}. The morphisms
\[
 t_m:J\to\Pic^m(C),\qquad
 b\longmapsto\mathcal O_C(mp_0)\otimes b^{\otimes m},
 \qquad \beta_m t_m:J\to A
\]
are surjective, the first being multiplication by $m$
followed by translation. The inverse images of $V_m$ and $O_m$ under the respective
maps are nonempty opens of $J_{\bar K}$, hence intersect.
Moreover, $J(K)$ is dense over $\bar K$: a proper closed
locus over a finite extension containing $J(K)$ would,
on taking the union of its Galois conjugates, give a proper
closed locus defined over $K$ containing $J(K)$.
Choose $b\in J(K)$ in their intersection and set
\[
 L=t_m(b),\qquad
 a=m(i(p_0)+\varphi(b)),\qquad c=-i(p_0)-\varphi(b).
\]
Put $F_a=\beta_m^{-1}(a)$. By construction, $mc=-a$,
$a\in O_m$ and $L\in(F_a\cap V_m)(K)$. Translation by $L$
identifies $F_a$ with $J_0$ over $K$.

Since $F_a\cap V_m\ne\varnothing$, the generic point
$\eta$ of the integral $F_a$ represents a nonspecial
line bundle $L_\eta$ on $C_E$, where $E=K(F_a)$.
Indeed, the rational point $p_0$ ensures that Picard classes
over both $K$ and $E$ are represented by actual line bundles,
by the rigidified Picard functor
\cite[Lemmas~44.4.3 and~44.6.1, Tags~0B9N and~0B9U]{Stacks}.
Riemann--Roch gives $h^0(C_E,L_\eta)=m-g+1>0$, so $L_\eta$
has an effective divisor over $E$. The scheme-theoretic
Abel--Jacobi fiber is its complete linear system
\cite[Theorem~3.13 and Remark~5.6(c)]{MilneJV}, namely the
projective space of lines in $H^0(C_E,L_\eta)$.
Thus the generic fiber of $S_a=\alpha_m^{-1}(F_a)\to F_a$
is $\PP_E^{m-g}$ over $E$, not merely after extending
scalars, and the map is dominant. Since $S_a$ is smooth and geometrically integral by
Proposition~\ref{prop:surj}, its function field is the function field of the generic
fiber, hence purely transcendental of degree $m-g$ over
$E=K(J_0)$. Thus
\[
 S_a\sim_{\mathrm{bir},K}J_0\times\PP^{m-g}.
\]

By Theorem~\ref{thm:CD} and birational invariance, $S_a$ has WHP
(if $J_0=0$, use HP of projective space).
The morphism $j_a$ is defined over $K$ and satisfies the
fundamental-group hypotheses of Theorem~\ref{thm:incidence}
by Proposition~\ref{prop:surj}. The complement of the free
locus in $A_0^m$ has codimension $d\geq2$, as shown in the
proof of that proposition. Hence $A_0^m/S_m$ has HP over $K$.
All choices of $b,a,c$ were made over the fixed field $K$,
which therefore works for every $m\geq\max\{d+1,g\}$.
\end{proof}

\begin{corollary}\label{cor:generalexist}
For every abelian variety $A/k$ of dimension at least two over a
finitely generated field of characteristic zero, there exist $m_0$ and a finite extension $K/k$ such that $A_0^m/S_m$ has HP over $K$ for all $m\geq m_0$.
\end{corollary}

\begin{proof}
A smooth connected complete-intersection curve cut out by
successive general very ample hyperplanes in $A_{\bar k}$
exists by Bertini. At each step the Lefschetz theorem gives
a surjection on \'etale fundamental groups
\cite[Expos\'e X, Lemme~2.10]{SGA1}. By comparison, the image
in the integral lattice $H_1(A(\C),\Z)$ is profinitely dense,
hence equals the lattice, since every nonzero finitely
generated abelian group has a nontrivial finite quotient.
The curve is thus integrally primitive.
It suffices to apply Theorem~\ref{thm:zerosum}.
\end{proof}
\bigskip
\section{Proof of the main theorem}\label{sec:genus}
\bigskip
For an abelian surface, Theorem~\ref{thm:zerosum} applies
for all $m\geq3$ provided there is an integrally primitive
curve of genus at most three. We construct the required
connected-kernel Jacobian quotient by gluing polarizations.

\begin{theorem}\label{thm:genus}
Every abelian surface over an algebraically closed field of
characteristic zero is a connected-kernel quotient of the Jacobian
of a smooth projective connected curve of genus at most three.
\end{theorem}

\begin{proof}
Put $B=A^\vee$. It suffices to embed $B$ as an abelian
subvariety of a Jacobian of genus at most three, since
duality and the principal polarization of the Jacobian
then give the required quotient with connected kernel.

Work first over $\C$. If $B$ is not a product of elliptic
curves, take a primitive ample class in $\NS(B)$, obtained by
dividing an ample class by its maximal integral divisor in
the torsion-free lattice $\NS(B)$; the divided class remains
ample. Its type is $(1,e)$, since otherwise dividing its integral
alternating form by the first elementary divisor would
contradict primitivity by the integral $(1,1)$ theorem. If $e=1$,
the principal polarization is indecomposable, and $B$
itself is a genus-two Jacobian \cite[Theorem~4]{OU}.
For $e>1$, choose a line bundle $L_B$ in the primitive
ample class. Its restriction to any elliptic subvariety
$v:F\hookrightarrow B$ has degree at least two, for if the
degree were one the homomorphism
$(v^\vee\lambda_{L_B}v)^{-1}v^\vee\lambda_{L_B}$ would
retract $B$ onto $F$. Addition identifies $B$ with the
product of $F$ and the kernel of the retraction (which is
connected since $B$ is connected), a contradiction.
In the product case, take instead the exterior product
of line bundles of degrees two and three on the two factors.
Its type is $(1,6)$ and its restriction to each elliptic
subvariety has degree at least two: at least one projection
is nonconstant and contributes at least its factor's
polarization degree.

We are thus reduced to a polarization $L_B$ of type $(1,e)$
with $e>1$ and no elliptic subvariety of polarization degree one.
Choose an elliptic curve $E$ not isogenous to any elliptic
subvariety of $B$, with a polarization $L_E$ of degree $e$.
Such an $E$ exists: by complete reducibility
\cite[Proposition~12.1]{MilneAV}, only finitely many elliptic
isogeny classes occur in $B$, whereas every elliptic
isogeny class over $\C$ is countable (finite subgroups of
an elliptic curve form a countable set). The complex
$j$-line is uncountable. Both polarization kernels are
isomorphic to $(\Z/e\Z)^2$
with a perfect alternating pairing into the group of
$e$-th roots of unity. In each, a symplectic basis has
pairing a fixed primitive $e$-th root; identifying the
first basis vectors and negating the second gives an
anti-isometry. Its
graph $\Gamma$ is isotropic of order $e^2$, hence maximal
isotropic for the product pairing, and meets each factor
trivially as a subgroup scheme in characteristic zero. By polarization descent \cite[Corollary~6.3.5]{BL}
and the complementary-type gluing construction
\cite[Proposition~7 and Corollary~3(2)]{Borowka}, the quotient
\[
 q:B\times E\longrightarrow J=(B\times E)/\Gamma
\]
has an ample line bundle $\Theta$ with
$q^*\Theta\simeq L_B\boxtimes L_E$. Its polarization is principal: the associated polarization
isogeny of the product has degree $e^4$,
and the identity
$\lambda_{q^*\Theta}=q^\vee\lambda_\Theta q$
gives $e^4=(\deg q)^2\deg\lambda_\Theta$, since
$\deg q=\deg q^\vee=e^2$
\cite[Theorem~11.1]{MilneAV}.
Since $\Gamma$ meets each factor trivially, both factors embed
with their prescribed restricted polarizations.

We claim that $(J,\Theta)$ is indecomposable. Otherwise,
as $\dim J=3$, it has a principally polarized elliptic
factor $F$. The identity component of $q^{-1}(F)$ is elliptic
and maps onto $F$. By the choice of $E$, it cannot project nontrivially to
both $B$ and $E$. Hence $F$ lies in one of the embedded
factors, where the restriction of $\Theta$ has degree at least
two, a contradiction. By the classical
low-dimensional Schottky theorem
\cite[Notation~3 and Theorem~4]{OU} (see also \cite[\S~3]{BR}),
$(J,\Theta)$ is the Jacobian of a smooth genus-three curve.
Indeed, a reducible curve of compact type has a decomposable
canonical principal polarization; indecomposability forces
the curve in the theorem to be irreducible and smooth.
This proves the required embedding over $\C$.

For an arbitrary algebraically closed field $F$ of
characteristic zero, choose a model of $B$ over an
algebraically closed subfield $F_0\subset F$ obtained by
taking the algebraic closure of a finitely generated
field of definition. Embed $F_0$ into $\C$ and apply the
complex construction to this model. Spread out the pointed curve,
with a projective embedding, and the embedding of the constant
abelian variety $B$ into its relative Jacobian over a finitely
generated $F_0$-subalgebra of $\C$. After localization the curve
is smooth and projective with geometrically connected
fibers, and the homomorphism is a closed immersion
\cite[Lemmas~32.10.1 and~32.8.5, Tags~01ZM and~01ZP]{Stacks}.
The genus is constant in this smooth proper family, and
the relative Jacobian is an abelian scheme compatible with
base change \cite[\S~9.4, Proposition~4]{BLR}.
The homomorphism condition descends by finite presentation.
Specializing at a closed point (with residue field $F_0$)
and extending scalars to $F$ gives the required embedding
$\iota:B\hookrightarrow J(C)$ over $F$.
By complete reducibility, $\iota^\vee:J(C)^\vee\to B^\vee=A$
is surjective: the dual of an isogeny
$B\times B'\to J(C)$ extending $\iota$ is an isogeny onto
$B^\vee\times(B')^\vee$, and projection to $B^\vee$ is
$\iota^\vee$. Its kernel is connected. Otherwise, quotienting
by its identity component would factor $\iota^\vee$ through
a nontrivial isogeny; dualizing would give a nontrivial
isogeny as the first factor of $\iota$, contradicting that
$\iota$ is an embedding \cite[Theorem~11.1 and
Proposition~12.1]{MilneAV}. Composing $\iota^\vee$ with the
canonical principal polarization
\cite[Theorem~6.6]{MilneJV} gives the required
connected-kernel quotient.
\end{proof}

\begin{proof}[Proof of Theorem~\ref{thm:main}]
For $n=1$, identify $A_0^2$ with $A$ by $a\mapsto(a,-a)$;
the transposition acts by $[-1]$. Hilbert--Chow identifies
$K_1(A)$ birationally with $A/\{\pm1\}$; over $\bar k$,
it is the Kummer K3 surface associated to $A$
\cite[\S~7, Th\'eor\`eme~4]{Beauville}. By \cite[Corollary~A]{GCMEnriques}, it
has HP over some finite extension $k_1/k$.

By Theorem~\ref{thm:genus}, there exists an integrally primitive
morphism $C\to A_{\bar k}$ with $g(C)\leq3$, by composing
an Abel--Jacobi map with the connected-kernel quotient.
Applying Theorem~\ref{thm:zerosum} over $k_1$ gives a single
finite extension $K/k_1$ such that $A_0^m/S_m$ has HP over
$K$ for all $m\geq3$.

By base-change compatibility of finite group quotients,
the scheme-theoretic zero fiber of $\Sym^{n+1}A\to A$ is precisely $A_0^{n+1}/S_{n+1}$.
The Hilbert--Chow morphism is an isomorphism over the
distinct-point locus. For $n\geq2$ this locus in the
zero-sum quotient is nonempty by the diagonal codimension
calculation above; its inverse image is therefore nonempty,
and it is dense on both sides by integrality.
It thus induces a birational map
\[
 K_n(A)\dashrightarrow A_0^{n+1}/S_{n+1}.
\]
Birational invariance gives HP for $K_n(A)_K$ when $n\geq2$,
and preservation of HP under finite extensions gives HP for
$K_1(A)_K$ as well.
\end{proof}
\bigskip

{\noindent\textbf{Funding}}
\medskip

This work was supported by the Fundamental Research Funds of Shandong University
under Grant No.~11140075614046, the Future Program for Young Scholars of Shandong University under Grant No.~11140089964236, and the National Natural Science Foundation of China under Grant Nos.~11601276 and 11771426.
\bigskip
\bigskip

{\noindent\textbf{Acknowledgments}}
\medskip

The author would like to express sincere gratitude to Professors Baohua Fu and Kejian Xu for their constant encouragement and support.
\bigskip
\bigskip

{\noindent\textbf{Declaration of AI Use.}} The author used ChatGPT (OpenAI) to assist with language editing and preliminary mathematical discussions. All mathematical statements and proofs were independently verified by the author, who takes full responsibility for the manuscript.

\bigskip
{\small

\noindent
{\bf Ze Xu}\\ School of Mathematics, Shandong University, 27 South Shanda Road, Jinan, Shandong 250100, P. R. China\\
{\bf Email: xuze@sdu.edu.cn}

}
\end{document}